\documentclass[11pt]{article}
\usepackage{graphicx} 
\usepackage{amssymb, amsmath, amsfonts,latexsym, oldgerm,amscd,amsthm}
\usepackage[english]{babel}
\usepackage[utf8]{inputenc}
\usepackage[autostyle, english = american]{csquotes}
\MakeOuterQuote{"}
\usepackage{relsize}
\usepackage{mathtools}
\usepackage{url}
\usepackage[makeroom]{cancel}
\usepackage[margin=2.8cm]{geometry}
\usepackage{comment}
\usepackage{hyperref}
\hypersetup{
    colorlinks=true,
    linkcolor=blue,     
    citecolor=blue,     
    urlcolor=blue,      
    filecolor=blue      
}

\newtheorem{theorem}{Theorem}[section]
\newtheorem*{theorem*}{Theorem}
\newtheorem{lemma}[theorem]{Lemma}

\newtheorem{definition}[theorem]{Definition}

\newtheorem{remark}[theorem]{Remark}

\newcommand{\GL}{\mathrm{GL}}
\newcommand{\SL}{\mathrm{SL}}

\newcommand{\En}{\mathrm{E}}
\newcommand{\Sp}{\mathrm{Sp}}
\newcommand{\ESp}{\mathrm{ESp}}

\begin{document}

\begin{center}
{ 
       {\Large \textbf { \sc  Analogue of Tits's Result for Elementary Symplectic Group with respect to an Alternating Matrix
                               }
       }
\\

\medskip

{\sc Sunil Rampuria\textsuperscript{1},
      Ruddarraju Amrutha\textsuperscript{2},
      Pratyusha Chattopadhyay\textsuperscript{3}}\\[2mm]
{\footnotesize \textsuperscript{1,3}\it{Department of Mathematics, Birla Institute of Technology and Science Pilani, Hyderabad Campus, Medchal, Telangana 500078, India}}\\
{\footnotesize \textsuperscript{2}\it{Department of Mathematics, Indian Institute of Technology Bombay, Powai, Mumbai, Maharashtra 400076, India}}\\
{\footnotesize \it{e-mail: \textsuperscript{1}p20200058@hyderabad.bits-pilani.ac.in, \textsuperscript{2}amrutharuddarraju96@gmail.com, \textsuperscript{3}pratyusha@hyderabad.bits-pilani.ac.in}}
}
\end{center}

\thispagestyle{empty}

\hrulefill

\begin{abstract}
\noindent We prove an analogue of Tits's result for the elementary symplectic group with respect to an alternating matrix. More precisely, for a commutative ring $R$ with $R = 2R$, an ideal $I$ of $R$, and an invertible alternating matrix $\varphi$ of size $2n$ with $n \geq 3$, where the Pfaffian of $\varphi$ is $1$, we show that $\ESp_{\varphi}(R, I^2) \subseteq \ESp_{\varphi}(I)$. This generalizes Tits's result for the standard symplectic group, namely $\ESp_{2n}(R, I^2) \subseteq \ESp_{2n}(I)$ for $n \geq 3$. 
\end{abstract}



\section{Introduction}

A well known normality theorem of A.A. Suslin \cite{Sus} states that the elementary linear group $\En_n(R)$ is normal in the general linear group $\GL_n(R)$, for $n \geq 3$. The significance of this result can be appreciated when viewed through the lens of Serre's celebrated conjecture and its $K_1$-analogue. Serre's conjecture \cite{Serre}, now known as the Quillen-Suslin theorem, asserts that every finitely generated projective module over a polynomial ring $F[x_1, \ldots, x_r]$ over a field $F$ is free. Its $K_1$-analogue, due to Suslin, states that for $n \geq 3$, every element in $\SL_n(F[x_1, \ldots, x_r])$ is a product of elementary matrices over $F[x_1, \ldots, x_r]$. One of the principal applications of Suslin's normality theorem lies in its use in the proof of this $K_1$-analogue. Beyond these foundational applications, questions concerning the structural properties of linear groups over commutative rings, particularly relative to ideals, have since become objects of interest in their own right. In this direction, Suslin also proved a stronger relative version, establishing that if $I$ is an ideal of $R$, then $\En_n(R, I)$ is normal in $\GL_n(R)$, for $n \geq 3$.

\vskip 3mm
\noindent In a subsequent development, B. Nica (in \cite{Nica}) proved a ``true relative'' version of Suslin's theorem and, in the process, gave an elementary proof that $\En(R, I^2) \subseteq \En(I)$. This fact is a special case of a much more general result due to J. Tits (in \cite{Tits}), who proved it in the context of Chevalley groups over commutative rings. A. Stepanov (in \cite{Step}) reproved Tits's result for the elementary orthogonal group. The symplectic case was later addressed by P. Chattopadhyay (in \cite{Chat2}), who had given an alternative proof of the result that for a commutative ring $R$ with $R = 2R$, for an ideal $I$ of $R$, and $n \geq 3$, one has 
\[
\ESp_{2n}(R, I^2) \subseteq \ESp_{2n}(I).
\]

\noindent The present work extends the result from the standard symplectic group to the symplectic group with respect to any alternating matrix $\varphi$ whose Pfaffian is $1$. 
Our main theorem is the following:

\begin{theorem*}
Let $R$ be a commutative ring with $R = 2R$, let $I$ be an ideal of $R$, and let $\varphi$ be an invertible alternating matrix of size $2n$ with $n \geq 3$, where the Pfaffian of $\varphi$ is $1$. Then 
\[
\ESp_{\varphi}(R, I^2) \subseteq \ESp_{\varphi}(I).
\]
\end{theorem*}

\noindent 
For a local ring $R$, we show in Lemma~\ref{Pol} that 
\[
\ESp_{\varphi}(R[X], I^2[X]) \subseteq \ESp_{\varphi}(I[X]).
\]
This is achieved by conjugating the standard inclusion $\ESp_{2n}(R[X], I^2[X]) \subseteq \ESp_{2n}(I[X])$ using the fact that over a local ring, any alternating matrix $\varphi$ with Pfaffian 1 is congruent to the standard alternating matrix $\psi_n$ via an elementary matrix (Lemmas~\ref{CR3}--\ref{Swan}). To pass from local rings to arbitrary commutative rings, we establish a dilation lemma (Lemma~\ref{DP}) and a local-global principle for $\ESp_{\varphi\otimes R[X]}(I[X])$ (Theorem~\ref{LG}), allowing us to patch local elementary expressions into a global one using a finite partition of unity. This patching technique is a symplectic analogue of the methods used in the Quillen-Suslin theorem and its $K_1$-theoretic variants.

\vskip 3mm
\noindent The paper is organized as follows. Section $2$ recalls the necessary definitions and preliminary results concerning $\ESp_{\varphi}(R)$, and the behavior of generators under change of form. Section $3$ contains the proof of the local polynomial inclusion, the dilation lemma, the local-global principle, and finally the main theorem.

\section{Preliminaries}

\noindent Throughout, $R$ will represent a commutative ring with unity and $I$ will denote an ideal of $R$. We let $R^n$ denote the space of column vectors of length $n$ with entries in $R$, and $e_{i}\in R^n$ denote the column vector with $1$ in the $i$-{th} place, and $0$ everywhere else. The ring of matrices of size $r \times s$ with entries in $R$ is denoted by $M_{rs}(R)$. The ring of matrices of size $n \times n$ with entries in $R$ is denoted by $M_n(R)$. For $\alpha \in M_{rs}(R)$, we will denote by $\alpha^{\top},$ the transpose of $\alpha$ which is a matrix in $M_{sr}(R)$. The identity matrix of size $n \times n$ is denoted by $I_n$, and $e_{ij}$ denotes the $n \times n$ matrix which has 1 in the $(i, j)$-th position and $0$ everywhere else. For $\alpha \in M_m(R)$ and $\beta \in M_n(R)$, the matrix $\begin{pmatrix} 
\alpha & 0 \\
0 & \beta
\end{pmatrix}$, which is an element of $M_{m+n}(R)$, is denoted by $\alpha \perp \beta$. If $\mathfrak{P}$ is a prime ideal of $R$, we denote by $R_\mathfrak{P}$, the localization of $R$ at the prime ideal $\mathfrak{P}$.

\vskip 2mm
\begin{definition} 
\rm{For $n\geq 2$, the elementary linear group E$_{n}(R)$ is the subgroup of SL$_{n}(R)$ generated by the elementary matrices $E_{ij}(a) = I_{n} + ae_{ij}$, where $i\neq j$ and $a\in R$. 

\vskip 2mm 
\noindent The true relative elementary subgroup E$_{n}(I)$ is defined to be the subgroup of E$_{n}(R)$ generated by the elementary matrices $E_{ij}(x)$ with $x$ $\in$ $I$.

\vskip 2mm 
\noindent
The relative elementary subgroup E$_{n}(R,I)$ is the normal closure of E$_{n}(I)$ in E$_{n}(R)$. This is generated by elements of the form $E_{kl}(a)E_{ij}(x)E_{kl}(-a)$, where $a \in R$ and $x \in I$ (see \cite{Vas}, Lemma 8).}

\end{definition}
\vskip 3mm
\begin{definition} 
\rm{Given an invertible alternating matrix $\varphi$ of order $2n$, the symplectic group with respect to any alternating matrix $\varphi$ is defined as \[\mathrm{Sp}_{\varphi}(R)\coloneqq\left\{M\in\text{GL}_{2n}(R)\mid M^{\top}\varphi M=\varphi \right\}.\]
An element of $\mathrm{Sp}_{\varphi}(R)$ is called a $\varphi$-symplectic matrix.

\vskip 2mm
\noindent The matrix $\psi_{n}$ = $\sum\limits_{i=1}^{n} e_{2i-1,2i} - \sum\limits_{i=1}^{n} e_{2i,2i-1}$ is called the standard alternating matrix of order $2n$.

\vskip 2mm
\noindent Also note that $\psi_{n}=\begin{pmatrix}
\psi_{n-1} & 0 \\
0 & \psi_{1}
\end{pmatrix}$, where $\psi_{1}=\begin{pmatrix}
0 & 1 \\
-1 & 0
\end{pmatrix}$.

\vskip 3mm
\noindent Symplectic group of order $2n$ is defined as Sp$_{2n}(R)\coloneqq\left\{M\in\text{GL}_{2n}(R)\mid M^{\top}\psi_{n}M=\psi_{n}\right\}$. An element of the symplectic group is called a symplectic matrix.}
\end{definition}

\vskip 2mm
\begin{definition}  
\rm{ Let $\sigma$ be the permutation of $\{1,2,\dots,2n\}$ defined as $\sigma(2i) = 2i-1$, $\sigma(2i-1) = 2i$. For $z \in R$, $1\leq i\neq j \leq 2n$, we set up (as in \cite{Kop})
	\begin{center}
	    $se_{ij}(z)=
    \begin{cases}
      I_{2n} + ze_{ij} & \text{if } i = \sigma(j),\\
      I_{2n} + ze_{ij} -(-1)^{i+j}ze_{\sigma(j)\sigma(i)} & \text{if } i \neq \sigma(j).\\
    \end{cases}$
    \end{center}
\vskip 2mm 

\noindent Note that $se_{ij}(z)$ belong to Sp$_{2n}(R)$ and are called elementary symplectic matrices. Subgroup of Sp$_{2n}(R)$ generated by $se_{ij}(z)$ is called elementary symplectic group and is denoted by ESp$_{2n}(R)$.

\vskip 2mm
\noindent The true elementary symplectic subgroup ESp$_{2n}(I)$ is defined to be the subgroup of ESp$_{2n}(R)$ generated by the elementary symplectic matrices $se_{ij}(x)$, where $x\in I$.

\vskip 2mm
\noindent The relative elementary symplectic subgroup ESp$_{2n}(R,I)$ is the normal closure of ESp$_{2n}(I)$ in ESp$_{2n}(R)$. This is generated by elements of the form $se_{kl}(a)se_{ij}(x)se_{kl}(-a)$, where $a \in R$ and $x \in I$.

}

\vskip 2mm
\noindent
We denote by $\mathrm{ESp}_{2n}^{1}(R,I)$ the subgroup of $\mathrm{ESp}_{2n}(R)$
generated by the elements of the form $se_{1i}(a)$ and $se_{j1}(x)$, where
$a \in R$, $x \in I$, and $2 \leq i,j \leq 2n$.
\end{definition}

\vskip 2mm
\begin{definition} \rm{Let $\varphi$ be an invertible alternating matrix of size $2n$ of the
form
$\begin{pmatrix} 0 & -c^{\top} \\ c & \nu \end{pmatrix}$, and $\varphi^{-1}$ be of the form
$\begin{pmatrix} 0 & d^{\top} \\ -d & \mu \end{pmatrix}$, where $c, d \in R^{2n-1},$ and $\nu, \mu \in M_{2n-1}(R)$.
Given any $v \in R^{2n-1}$, define the matrices $\alpha$ and $\beta$ as
\[\begin{aligned}
\alpha &:= \alpha_\varphi(v) := I_{2n-1} + d v^{\top} \nu,\\
\beta &:= \beta_\varphi(v) := I_{2n-1} + \mu v c^{\top}.
\end{aligned}\]
L.N. Vaserstein constructed these matrices in \cite{SusVas} (Lemma 5.9). Note that  $\alpha, \beta \in E_{2n-1}(R)$ (\cite{SusVas}, Lemma 2.2). Using these
matrices, Vaserstein constructed the following matrices (\cite{SusVas}):
\[
C_\varphi(v) := \begin{pmatrix} 1 & 0 \\ v & \alpha \end{pmatrix}, \qquad
R_\varphi(v) := \begin{pmatrix} 1 & v^{\top} \\ 0 & \beta \end{pmatrix}.
\]
(The notation $C_\varphi(v)$ and $R_\varphi(v)$ has been taken from \cite{ChatRao2}, Definition 3.3). Note that $C_\varphi(v), R_\varphi(v)$ belong to $\Sp_\varphi(R)$. The elementary symplectic group $\ESp_\varphi(R)$ with respect to the invertible alternating matrix $\varphi$ is a subgroup of $\Sp_\varphi(R)$ generated by $C_\varphi(v)$ and $R_\varphi(v)$, for
$v \in R^{2n-1}$. We denote by $\ESp_\varphi(I)$ a subgroup of $\ESp_\varphi(R)$ generated by
the elements $C_\varphi(v)$ and $R_\varphi(v)$, for $v \in I^{2n-1}(\subseteq R^{2n-1})$. The relative elementary
symplectic group $\ESp_\varphi(R, I)$ is the normal closure of $\ESp_\varphi(I)$ in $\ESp_\varphi(R)$.}
\end{definition}

\section{Main Result}

In \cite{Chat2}, Chattopadhyay had stated an elementary proof of the Tits's result for the symplectic case that $\ESp_{2n}(R,I^{2})$ is contained in $\ESp_{2n}(I)$, for a commutative ring $R$ with $R = 2R$, an ideal $I$ of $R$, and $n \geq 3$. In this section, we extend this result to the  relative elementary symplectic group with respect to any alternating matrix $\varphi$ (see Theorem \ref{MR}). We will show that the $\ESp_{\varphi}(R,I^{2})$ is contained in $\ESp_{\varphi}(I)$. We proceed by stating some Lemmas required to prove our result, including the dilation and local-global principle for $\ESp_{\varphi \otimes R[X]}(I[X])$ (Lemma \ref{DP}, Theorem \ref{LG}).

\begin{lemma}[\cite{Chat2}, Theorem 3.9]
\label{C2}
    Let $R$ be a commutative ring with $R = 2R$ and $I$ be an ideal of $R$. Then 
$\ESp_{2n}(R, I^2) \subseteq \ESp_{2n}(I)$, for $n \geq 3$.
\end{lemma}

\begin{lemma}[\cite{ChatRao2}, Lemma 3.5]
\label{CR1}
Let $R$ be a commutative ring with $R = 2R$ and $n \geq 2$. For the standard alternating matrix $\psi_n$ we have,
\[
\ESp_{\psi_n}(R) = \ESp_{2n}(R),
\]
\[
\ESp_{\psi_n}(R, I) = \ESp_{2n}(R, I).
\]
\end{lemma}

\begin{remark}
    The above lemma shows that $\ESp_{\varphi}(R)$ is a generalization of $\ESp_{2n}(R)$.
\end{remark}

\begin{lemma}[\cite{AC}, Lemma 3.5]
\label{CR2}   
Let $\varphi$ and $\varphi^*$ be two invertible alternating matrices such that
$\varphi = (1 \perp \epsilon)^{\top}\varphi^*(1 \perp \epsilon)$, for some 
$\epsilon \in \En_{2n-1}(R, I)$. Then,
\[
\ESp_{\varphi}(R, I) = (1 \perp \epsilon)^{-1}\ESp_{\varphi^*}(R, I)(1 \perp \epsilon).
\]
\end{lemma}

\begin{lemma}
\label{phi phi* I}
Let $\varphi$ and $\varphi^*$ be two invertible alternating matrices such that
$\varphi = (1 \perp \epsilon)^{\top}\varphi^*(1 \perp \epsilon)$, for some 
$\epsilon \in \En_{2n-1}(R)$. Then,
\[
\ESp_{\varphi}(I) = (1 \perp \epsilon)^{-1}\ESp_{\varphi^*}(I)(1 \perp \epsilon).
\]
\end{lemma}
\noindent \textit{Proof :} The elementary generators of $\mathrm{ESp}_\varphi(I)$ and $\mathrm{ESp}_{\varphi^*}(I)$ satisfy the following identities: For $v\in I^{2n-1}\subseteq R^{2n-1},$
\[\begin{aligned}
C_\varphi(v)&= (1\perp\epsilon)^{-1}C_{\varphi^*}(\epsilon v)(1\perp\epsilon),\\
R_\varphi(v)&= (1\perp\epsilon)^{-1}R_{\varphi^*}((\epsilon^\top)^{-1}v)(1\perp\epsilon).
\end{aligned}\]
As $v\in I^{2n-1},$ we have $\epsilon v,(\epsilon^{\top})^{-1}v\in I^{2n-1}$ and it follows from the above identities that $\ESp_{\varphi}(I) \subseteq (1 \perp \epsilon)^{-1}\ESp_{\varphi^*}(I)(1 \perp \epsilon).$ The other inclusion follows from the following identities:
\[\begin{aligned}
(1\perp\epsilon)^{-1}C_{\varphi^*}(v)(1\perp\epsilon)& =C_\varphi(\epsilon^{-1}v),\\
(1\perp\epsilon)^{-1}R_{\varphi^*}(v)(1\perp\epsilon)&= R_\varphi(\epsilon^\top v). 
\end{aligned}\]
\hfill $\square$

\begin{lemma}[\cite{ChatRao2}, Remark 4.3]
\label{CR3}
Let $R$ be a local ring and $\varphi$ be an alternating
matrix of size $2n$ over $R$ with Pfaffian $1$. Then 
$\varphi = \epsilon^{\top}\psi_{n}\epsilon$ for some $\epsilon \in \En_{2n}(R)$.
\end{lemma}

\begin{lemma}[\cite{ChatRao2}, Corollary 4.5]
\label{Swan}
For $n \geq 2$ and $\epsilon \in \En_{2n}(R)$, we have an $\epsilon_0 \in \En_{2n-1}(R)$ such that $\epsilon^{\top}\psi_{n}\epsilon = (1 \perp \epsilon_0)^{\top}\psi_{n}(1 \perp \epsilon_0)$.
\end{lemma}

\begin{lemma}
\label{AS1}   
Let $R$ be a commutative ring with $R=2R$ and $I$ be an ideal of $R$. Then the relative elementary symplectic group $\ESp_{2n}(R[X],I^{2}[X])$ is contained in the elementary symplectic group $\ESp_{2n}(I[X])$, for $n\geq 3$.
\end{lemma}

\noindent \textit{Proof :} By Lemma \ref{C2}, we get that $\ESp_{2n}(R[X],(I[X])^{2})\subseteq\ESp_{2n}(I[X])$, for $n\geq 3$. It suffices to show that $I^{2}[X]\subseteq (I[X])^{2}$. If $h(X) = \sum c_k X^k \in I^2[X]$, then each $c_k = \sum\limits_r a_{k,r} b_{k,r}$ with $a_{k,r}, b_{k,r} \in I$, so we get
\[
h(X) = \sum_k c_k X^k
     = \sum_k \Big( \sum_r a_{k,r} b_{k,r} \Big) X^k
     = \sum_{k}\sum_{r} \underbrace{(a_{k,r} X^k)}_{\in\, I[X]}
       \cdot \underbrace{b_{k,r}}_{\in\, I \subseteq I[X]}
     \in (I[X])^2.
\]
Thus $I^2[X] \subseteq (I[X])^2$. \hfill $\square$

\begin{lemma}
\label{Pol}   
Let $R$ be a local ring with $R=2R$ and $I$ be an ideal of $R$. Let $\varphi$ be an invertible alternating matrix with Pfaffian $1$. Then the relative elementary symplectic group $\ESp_{\varphi}(R[X],I^{2}[X])$ is contained in the elementary symplectic group $\ESp_{\varphi}(I[X])$.
\end{lemma}

\noindent \textit{Proof :} As $R$ is local and $\varphi$ is of Pfaffian $1$, by Lemma \ref{CR3} and Lemma \ref{Swan}, there exists an $\epsilon\in \En_{2n-1}(R)$ such that $\varphi = (1 \perp \epsilon)^{\top}\psi_{n}(1 \perp \epsilon)$. By Lemma \ref{CR1} and Lemma \ref{CR2}, we get \[\ESp_{\varphi}(R[X],I^{2}[X])=(1 \perp \epsilon)^{-1}\ESp_{2n}(R[X],I^{2}[X])(1 \perp \epsilon)\] and by Lemma \ref{phi phi* I}, we get \[\ESp_{\varphi}(I[X])=(1 \perp \epsilon)^{-1}\ESp_{2n}(I[X])(1 \perp \epsilon).\] By Lemma \ref{AS1}, we get $\ESp_{\varphi}(R[X],I^{2}[X])\subseteq\ESp_{\varphi}(I[X])$. \hfill $\square$

\vskip 4mm
\noindent \textbf{Notation.} For an alternating matrix $\varphi$,
\[ \Sp_{\varphi\otimes R[X]}(R[X]):=\{\alpha\in \GL_{2n}(R[X])\ :\ \alpha^\top \varphi \alpha=\varphi\}. \]
The elementary symplectic group $\ESp_{\varphi\otimes R[X]}(R[X])$ is the subgroup of $\Sp_{\varphi\otimes R[X]}(R[X])$, generated by $C_\varphi(v)$ and $R_\varphi(v)$, where $v\in (R[X])^{2n-1}.$

\begin{lemma} [\cite{ChatRao2}, Lemma 4.1]\label{gprod}
Let $G$ be a group, and $a_i, b_i \in G$, for $i = 1, \dots, n$. Then
\[
\prod_{i=1}^{n} a_i b_i
= \prod_{i=1}^{n} r_i b_i r_i^{-1} \prod_{i=1}^{n} a_i,
\]
where $r_i = \prod_{j=1}^{i} a_j$.
\end{lemma}

\begin{lemma}

\label{DP}   
Let $R$ be a commutative ring with $R = 2R$. Let $a \in R$ be a non-nilpotent element. Let $\varphi$ be an invertible alternating matrix of size $2n$ over $R$ such that over the local ring $R_a$ $
\varphi = (1 \perp \epsilon)^{\top} \psi_n (1 \perp \epsilon)$, for some $\epsilon \in E_{2n-1}(R_a)$, where $n \geq 2$. Let $\theta(X) \in \ESp_{\varphi \otimes R_a[X]}(I_a[X])$, with $\theta(0) = Id$. Then there exists $\theta^*(X) \in \ESp_{\varphi \otimes R[X]}(I[X])$ such that $\theta^*(X)$ localises to $\theta(bX)$, for some $b \in (a^d)$, $d \gg 0$, and $\theta^*(0) = Id$.
\end{lemma}

\noindent \textit{Proof :} As $\theta(X) \in \ESp_{\varphi \otimes R_a[X]}(I_a[X])$ and $
\varphi = (1 \perp \epsilon)^{\top} \psi_n (1 \perp \epsilon)$, for some $\epsilon \in E_{2n-1}(R_a)$ over the ring $R_a$, by Lemma \ref{CR1} and Lemma \ref{CR2}, we get an $\eta(X) \in \ESp_{2n}(I_a[X])$ such that $\theta(X) = (1 \perp \epsilon)^{-1} \eta(X) (1 \perp \epsilon)$. As $\theta(0) = Id$, we have $\eta(0) = Id$. There exist $a_l\in I_a$ and $f_l(X)\in I_a[X]$ such that
\[ \eta(X)=\prod\limits_l \text{se}_{i_lj_l}(a_l+Xf_l(X))=\prod\limits_l \text{se}_{i_lj_l}(a_l)\text{se}_{i_lj_l}(Xf_l(X)).\]
By Lemma \ref{gprod}, we get \[\eta(X)=\prod\limits_l \gamma_1\text{se}_{i_lj_l}(Xf_l(X))\gamma_l^{-1}\prod\limits_l\text{se}_{i_lj_l}(a_l),\] where $\gamma_l=\prod\limits_{k=1}^l\text{se}_{i_kj_k}(a_k)\in \ESp_{2n}(I_a)$. As $\eta(0) = Id$, we have \[\eta(X)=\prod\limits_l \gamma_1\text{se}_{i_lj_l}(Xf_l(X))\gamma_l^{-1}.\] So (by Lemma 2.10 and Lemma 3.1 of \cite{ChatRao}) we get $\eta(Y^{r}X) = \prod\limits_k \text{se}_{i_{k}j_{k}}(Y h_k(X, Y)/a^r)$, $r \gg 0$, where $h_k(X, Y) \in I[X, Y]$ and either $i_k = 1$ or $j_k = 1$. Let $e_i \in R^{2n-1}$. Note that for the standard alternating matrix $\psi_n$, we have
\[
C_{\psi_n}(v) = 
\begin{pmatrix}
1 & 0 \\
0 & \alpha
\end{pmatrix}
\begin{pmatrix}
1 & 0 \\
v & I_{2n-1}
\end{pmatrix}
= \prod_{i=2}^{2n} se_{i1}(a_{i-1}),
\]
\[
R_{\psi_n}(v) =
\begin{pmatrix}
1 & 0 \\
0 & \beta
\end{pmatrix}
\begin{pmatrix}
1 & v^{\top} \\
0 & I_{2n-1}
\end{pmatrix}
= \prod_{i=2}^{2n} se_{1i}(a_{i-1}),
\]
where $v=(a_1, \dots, a_{2n-1})^\top \in R^{2n-1}$. From this we get that $\eta(Y^r X)$ is a product of elements of the form $C_{\psi_{n}} ((Y h_{k}(X, Y)/a^{r}) e_i)=(1 \perp \varepsilon) C_\varphi((Y h_{k}(X, Y)/a^r) (\varepsilon^{-1})e_i) (1 \perp \varepsilon)^{-1}$ or $R_{\psi_{n}}((Y h_{k}(X, Y)/a^{r}) e_j)=(1 \perp \varepsilon) R_\varphi((Y h_{k}(X, Y)/a^r) \varepsilon^\top e_j \varepsilon) (1 \perp \varepsilon)^{-1}$. So, we get that $\theta(Y^{r} X)$ is a product of elements of the form $C_\varphi((Yh_{k}(X, Y)/a^r) e_i(\varepsilon^{\top})^{-1})$ or $R_\varphi((Yh_{k}(X, Y)/a^r) e_j \varepsilon)$. Let $t$ be the maximum power of $a$ appearing in the denominators of $\varepsilon$ and $(\varepsilon^{\top})^{-1}$. Set $d = r + t$. Define $\theta^*(X, Y)$ as product of elements of the form $C_\varphi(Yh_{k}(X, a^d Y)  a^{t} e_i (\varepsilon^{\top})^{-1})$ and $R_\varphi(Yh_{k}(X, a^d Y)  a^{t}  e_j \varepsilon)$. Note that $\theta^*(X, Y) \in \ESp_{\varphi \otimes R[X,Y]} (I[X, Y])$. We obtain $\theta^*(X)$ substituting $Y=1$ in $\theta^*(X, Y)$. Clearly $\theta^*(X)$ localises to $\theta(b X)$ for some $b \in (a^d)$, and $\theta^*(0) = Id$. \hfill $\square$

\begin{theorem}
\label{LG}
Let $R$ be a commutative ring with $R=2R$ and let $I$ be an ideal of $R$. Let $\varphi$ be an invertible alternating matrix of size $2n$, with $n\geq 2$ and Pfaffian $1$. Let $\theta(X) \in \Sp_{\varphi \otimes R[X]}(R[X])$, with $\theta(0) = Id$. 
If $\theta(X)_\mathfrak{m} \in \ESp_{\varphi \otimes R_\mathfrak{m}[X]}(I_\mathfrak{m}[X])$ for all maximal ideals $\mathfrak{m}$ of $R$, then $\theta(X) \in \ESp_{\varphi \otimes R[X]}(I[X])$.
\end{theorem}

\noindent \textit{Proof :} Note that for each maximal ideal $\mathfrak{m}$ of $R$, there exists an element $a_{\mathfrak{m}} \in R \setminus \mathfrak{m}$ such that 
$\theta(X)_{a_{\mathfrak{m}}} \in \ESp_{\varphi \otimes R_{a_{\mathfrak{m}}}[X]}(I_{a_{\mathfrak{m}}}[X])$. As $R_{\mathfrak{m}}$ is a local ring and $\varphi$ is of Pfaffian 1, by Lemma \ref{CR3} and Lemma \ref{Swan}, there exists $\epsilon \in \En_{2n-1}(R_{\mathfrak{m}})$ such that $\varphi = (1 \perp \epsilon)^{\top} \psi_n (1 \perp \epsilon)$ over $R_\mathfrak{m}$. Let $\gamma(X, Y) = \theta(X+Y)_{a_\mathfrak{m}} \theta(Y)_{a_\mathfrak{m}}^{-1}$. It is clear that 
$\gamma(X, Y) \in \ESp_{\varphi \otimes R_{a_\mathfrak{m}}[X,Y]} (I_{a_\mathfrak{m}}[X, Y])$ 
and $\gamma(0, Y) = Id$. So by Lemma \ref{DP}, we get $\gamma(b_\mathfrak{m} X, Y) \in \ESp_{\varphi \otimes R_{a_\mathfrak{m}}[X,Y]} (I_{a_\mathfrak{m}}[X, Y])$, where $b_\mathfrak{m} \in (a_{\mathfrak{m}}^{d})$ for $d \gg 0$. As the ideal generated by $a_{\mathfrak{m}}^{d}$'s is the whole ring $R$, we get $c_1 a_{\mathfrak{m}_{1}}^{d} + \cdots + c_k a_{\mathfrak{m}_{k}}^{d} = 1$, for some $c_i \in R$. Let $b_{\mathfrak{m}_i} = c_i a_{\mathfrak{m}_{i}}^{d} \in (a_{\mathfrak{m}_{i}}^{d})$. It is easy to see that 
$\theta(X) = \prod\limits_{i=1}^{k-1} \gamma(b_{\mathfrak{m}_i} X, T_i) \gamma(b_{\mathfrak{m}_k} X, 0)$, where $T_i = b_{\mathfrak{m}_{i+1}} X + \cdots + b_{\mathfrak{m}_k} X$. Each term in the right hand side of this expression belongs to $\ESp_{\varphi \otimes R[X]}(I[X])$, and hence $\theta(X) \in \ESp_{\varphi \otimes R[X]}(I[X])$. \hfill $\square$

\begin{theorem}
\label{MR}
Let $R$ be a commutative ring with $R=2R$ and let $I$ be an ideal of $R$. Let $\varphi$ be an invertible alternating matrix of size $2n$, with $n\geq 3$ and Pfaffian $1$. Then $\ESp_{\varphi}(R,I^{2})$ is contained in $\ESp_{\varphi}(I)$.
\end{theorem}

\noindent \textit{Proof :} Note that any element of $\ESp_{\varphi}(R,I^{2})$ is a product of elements of the form $\gamma\delta\gamma^{-1}$, where $\gamma\in \ESp_{\varphi}(R)$ and $\delta=C_{\varphi}(v)$ or $R_{\varphi}(v)$, with $v\in (I^2)^{2n-1}$. Define \[\beta(X)= \begin{cases}
\gamma C_{\varphi}(vX)\gamma^{-1}, & \text{if } \delta=C_{\varphi}(v), \\
\gamma R_{\varphi}(vX)\gamma^{-1}, & \text{if } \delta=R_{\varphi}(v).
\end{cases}\] 
\vskip 2mm
\noindent So $\beta(X)\in \ESp_{\varphi \otimes R[X]}(R[X],I^{2}[X])$.

\vskip 2mm
\noindent Let $\mathfrak{m}$ be a maximal ideal of $R$. Then $\beta(X)_\mathfrak{m}\in \ESp_{\varphi \otimes R_\mathfrak{m}[X]}(R_\mathfrak{m}[X],I_\mathfrak{m}^{2}[X])$. As $R_\mathfrak{m}$ is a local ring, by Lemma \ref{Pol}, $\beta(X)_\mathfrak{m}\in \ESp_{\varphi \otimes R_\mathfrak{m}[X]}(I_\mathfrak{m}[X])$. Also note that $\beta(X)\in \Sp_{\varphi \otimes R[X]}(R[X])$ with $\beta(0)=Id$, so by Lemma \ref{LG}, we get $\beta(X)\in \ESp_{\varphi \otimes R[X]}(I[X])$. Substituting $X=1$, we get $\beta(1)=\gamma\delta\gamma^{-1}\in \ESp_{\varphi}(I)$. Therefore $\ESp_{\varphi}(R,I^{2})\subseteq \ESp_{\varphi}(I)$. \hfill $\square$

\vskip 2mm
\noindent

\begin{center}
\textbf{Acknowledgements}
\end{center}

\noindent The first author gratefully acknowledges the support and infrastructure provided by BITS–Pilani, Hyderabad campus, while also sincerely thanking the Council of Scientific and Industrial Research (CSIR), India, for the financial support provided through the research fellowship (CSIR File No. 09/1026(0035)/2020–EMR–I).


\begin{thebibliography}{99}



\bibitem{AC} R. Amrutha, P. Chattopadhyay, Normality theorem for elementary symplectic groups, Journal of Algebra and Its Applications (2025) Art. No. 2650212.
















\bibitem{Chat2} P. Chattopadhyay, An analogue of a result of Tits for transvection groups, Mathematische Zeitschrift 300 (3) (2022) 2719–2735.

\bibitem{ChatRao} P. Chattopadhyay, R. A. Rao, Equality of linear and symplectic orbits, Journal of Pure and Applied Algebra 219 (12) (2015) 5363–5386.

\bibitem{ChatRao2} P. Chattopadhyay, R. A. Rao, Equality of elementary linear and symplectic orbits with respect to an alternating form, Journal of Algebra 451 (2016) 46–64.



\bibitem{Kop} V. I. Kopeiko, The stabilization of symplectic groups over a polynomial ring, Mathematics of the USSR–Sbornik 34 (5) (1978) 655–669.

\bibitem{Nica} B. Nica, A true relative of Suslin’s normality theorem, L'Enseignement Mathématique 61 (2) (2015) 151–159.






\bibitem{Serre} J. P. Serre, Faisceaux algébriques cohérents, Annals of Mathematics 61 (2) (1955) 197–278.

\bibitem{Step} A. Stepanov, Elementary calculus in Chevalley groups over rings, Journal of Prime Research in Mathematics 9 (2013) 79–95.

\bibitem{Sus} A. A. Suslin, On the Structure of the Special Linear Group over Polynomial Rings, Mathematics of the USSR–Izvestiya 11 (2) (1977) 221–238.



\bibitem{SusVas} A. A. Suslin, L. N. Vaserstein, Serre’s problem on projective modules over polynomial rings and algebraic K–theory, Mathematics of the USSR–Izvestiya 10 (5) (1976) 937–1001.



\bibitem{Tits} J. Tits, Systèmes générateurs de groupes de congruence, Comptes Rendus de l'Académie des Sciences, Série A–B 283 (9) (1976) A693–A695.

\bibitem{Vas} L. N. Vaserstein, On the normal subgroups of GL$_{n}$ over a ring, Lecture Notes in Mathematics, Springer–Verlag, Berlin–New York, 854 (1981) 456–465.

\end{thebibliography}
\end{document}